\documentclass[a4paper,10pt,fleqn]{article}
\usepackage{amsmath,amssymb,amsthm,graphicx,subfigure,float,caption,epstopdf,tabularx,color, bm,amsfonts,epic}
\usepackage[top=1.25in, bottom=1.0in, left=1.0in, right=1.0in]{geometry}
\usepackage{appendix}
\usepackage{amssymb}
\usepackage{multirow}
\usepackage{mathrsfs}
\usepackage[table]{xcolor}
\usepackage[numbers,sort&compress]{natbib}
\usepackage{comment,enumerate,multicol,xspace}
\usepackage{fancyhdr}
\usepackage{soul}
\usepackage{enumerate}
\usepackage{makecell}
\definecolor{Cobalt}{rgb}{0.25,0.41,0.88}
\usepackage[linkcolor=Cobalt,anchorcolor=Cobalt,citecolor=Cobalt,colorlinks]{hyperref}
\usepackage{bbm}
\usepackage{algorithm}
\usepackage{algorithmic}
\usepackage{booktabs}
\usepackage{lineno}
\usepackage{dsfont}
\usepackage{cases}
\usepackage{pifont}
\usepackage{empheq}

\allowdisplaybreaks
\newtheorem{theorem}{Theorem}[section]

\newtheorem{example}[theorem]{Example}

\numberwithin{equation}{section}

\usepackage{indentfirst}
\graphicspath{{Fig}}

\begin{document}
\title{Finite element method with fractional left-rectangular and L1 temporal discretizations on a uniform temporal mesh for nonlinear constant-delay subdiffusion equations}
\author{Kaile Qiu$^{1}$,\quad Weiping Bu$^{1,2}$\footnote{Correspondence author. Email: weipingbu@xtu.edu.cn}
\\{\small $^1$ School of Mathematics and Computational Science, Xiangtan University, }
\\{\small Hunan 411105, China}
\\{\small $^2$ Hunan Key Laboratory for Computation and Simulation in Science and}
\\{\small Engineering, Hunan 411105, China}
}
\date{}
\maketitle
\begin{abstract}
This paper develops a numerical method for nonlinear subdiffusion equations with a Riemann--Liouville fractional derivative and a nonlinear source term that depends on both the current value of the unknown function and its value at a constant time delay.
By employing the fractional left rectangular rule and the L1 formula for time discretization on a uniform temporal mesh and the finite element method for spatial discretization, a fully discrete finite element scheme is proposed for the considered problems.
Under broader time regularity assumptions and a Lipschitz condition, the local truncation error estimates are established for the above two temporal fractional discretizations, thereby extending the classical results.
Since the discretization of the fractional integral of the nonlinear term involves both the unknown function and the delay term, existing methods cannot be directly applied to derive the stability and convergence of the numerical scheme. To overcome this difficulty, we introduce a novel matrix decomposition for the matrix form of the numerical scheme, which enables us to establish stability and local-in-time convergence results for the numerical scheme that do not involve growing Mittag-Leffler functions.
Finally, these established theoretical results are validated by some numerical tests.\\[2ex]
\textbf{Keywords:} Nonlinear constant-delay subdiffusion equation, finite element method, stability, local-in-time error estimate.\\[2ex]
\end{abstract}

\section{Introduction}
It is widely recognized that time delay is a common natural phenomenon, and delay differential equations have found extensive application in diverse fields \cite{Schiesser2020Time,Smithw2010An,Polyanin2024Delay}. In recent years, it has been noted that some systems inherently involve long-range memory and time delay, a feature that has prompted growing research interest in fractional delay differential models \cite{Rihan2021Delay,R2016Controllability,Carvalho2017A,S2020Fractional,F2021Fractional,Zhou2023Pattern,H2024Modeling}.
In this paper, we consider the following nonlinear delay subdiffusion equation
\begin{equation}\label{equ-1.1}
    \partial_t u(x,t) = p\partial_t^{1-\alpha} \Delta u(x,t)+ f(x,t,u(x,t),u(x,t-\tau)), \quad (x,t) \in \Omega_{K},
\end{equation}
with the initial
and boundary conditions
\begin{equation}\label{equ-1.2}
    u(x,t) = \phi(x,t), \quad x \in \Omega, -\tau\leq t\leq 0,
\end{equation}
\begin{equation}\label{equ-1.3}
    u(x,t) |_{\partial\Omega} = 0, \quad 0\leq t\leq K\tau,
\end{equation}
where $\alpha\in(0,1),\ p>0,$ $\Omega_K:=\Omega\times(0,K\tau]$ with $K \in \mathbb{N}^+$ and $\Omega:=(0,L),$ $\phi(x,t)\in C({\Omega} \times [-\tau,0])$,  $\tau >0$ is the delay,
$\partial_t $ denotes the first-order derivative operator with respect to $t,$ the Riemann-Liouville fractional integral and derivative operators ${}_0 I^{\alpha}_t $ and
$\partial_t^{1-\alpha}$  are defined by ${}_0 I^{\alpha}_tu(x,t)=\int_0^t \omega_{\alpha}(t-s)u(x,s)ds$ and $\partial_t^{1-\alpha} u(x,t)=\partial_t {}_0 I^{\alpha}_tu(x,t)$, respectively,
with $\omega_{\alpha}(t):=\frac{t^{\alpha-1}} {\Gamma(\alpha)}$.
To facilitate the subsequent theoretical analysis, we suppose that the nonlinear right hand function $f(x,t,u,v)$ is a continuous function that satisfies the following Lipschitz condition
\begin{equation}\label{Lipschitz condition}
    |f(x,t_1,u_1,v_1)-f(x,t_2,u_2,v_2)| \leq c_1|u_1-u_2|+c_2|v_1-v_2|+c_3|t_1-t_2|,
\end{equation}
where $c_1,c_2,c_3$ are Lipschitz constants.

For numerically solving nonlinear time fractional delay diffusion equations (NTFDDEs), many pioneering contributions were made in the early days.
In  \cite{Zhang2017Analysis,Li2018Convergence,Zhang2022Compact},
compact finite difference schemes were developed for NTFDDEs. To enhance the temporal convergence order, Refs. \cite{Zhao2018A,Ran2023A,Li2024A} employed L2-1$_\sigma$ formula to discretize the time fractional derivative and obtained second-order finite difference methods for NTFDDEs. By combining L2-1$_\sigma$ formula in time with finite element method in space, an efficient numerical scheme was proposed in \cite{Kumar2022A}. To improve spatial numerical accuracy, Refs. \cite{Mohebbi2019Finite,Omran2022An,Zaky2023An} adopted spectral methods for NTFDDEs. To facilitate the numerical analysis of finite difference scheme of NTFDDEs, Ref. \cite{Hendy2019A} established a novel discrete fractional Gr\"onwall inequality.
Recently, it was shown in Refs \cite{Tan2022L1,Cen2023The,Bu2024Finite} that the solutions to time-fractional constant-time-delay differential equations possess low regularity at multiple points.
Therefore, the multi-singularities of the exact solution make the aforementioned numerical methods, which were developed under the assumption that the exact solution is sufficiently smooth, difficult to apply in this case, thereby posing new challenges for numerically solving the time-fractional delay differential equations.
To overcome this difficulty, some efficient numerical methods have been proposed for the time fractional differential equations with constant time delay, e.g., Refs. \cite{Tan2022L1,Cen2023The,Cen2023Corrected,Bu2024Finite,Patel2025An,Ou2024Variable}.
What is more, for the subdiffusion equations involving distributed time delay and various time delay, Ref. \cite{Peng2024Unconditionally,Si2026Numerical} proposed efficient numerical methods
to capture the nonsmooth behavior of the exact solution at multiple points.

In recent, when considering a class of time fractional delay diffusion equations (TFDDEs) with Riemann-Liouville fractional derivative, our recent study shows that the multi-singularity is actually mitigated compared with the regularity results reported in the aforementioned works. Specifically, when the right-hand side function in Eq. (\ref{equ-1.1}) reduces to $f(x,t,u(x,t),u(x,t-\tau))=bu(x,t-\tau)+g(x,t)$, Ref. \cite{Bu2025Grunwald} implies that the considered problem will satisfy the following regularity: $|\partial_t u|\leq C(1+t^{\alpha-1}),$ $|\partial^2_t u|\leq C(1+t^{\alpha-2})$ for $t\in(0,\tau], $ and $|\partial^2_t u|\leq C(1+(t-\tau)^{\alpha-1})$ for $t\in((k-1)\tau,k\tau]$ for $k\geq2$, where $\partial^l_t$ denotes the $l$th-order temporal derivative operator, and $C$ is a constant. Thus,   based on the above result and to make our analysis extendable, similar to Refs. \cite{Liao2018Sharp,Li2021Sharp,Shen2024Second,Kelly2026Pointwise}, we assume that the exact solution to (\ref{equ-1.1})--(\ref{equ-1.3}) satisfies
\begin{equation}\label{equ-1.4}
|\partial^l_t u|\leq C(1+t^{\sigma_1-l}), t\in(0,\tau],
\end{equation}
and
\begin{equation}\label{equ-1.5}
|\partial^l_t u|\leq C(1+(t-\tau)^{\sigma_2+1-l} ), t\in(\tau,K\tau],
\end{equation}
where $\sigma_1, \sigma_2\in(0,1)\cup(1,2)$, $\sigma_1 \leq \sigma_2$ and $l=0,1,2$. In fact, when $\sigma_1=\sigma_2=\alpha$, it is clear that the above regularity assumption recovers the situation treated in Ref. \cite{Bu2025Grunwald} as a special case.

Considering that the non-uniform meshes can well capture the temporal singularity while uniform meshes can avoid round-off error arising from over-refinement of the mesh at low-regularity points, researchers currently either design numerical schemes for TFDDEs on non-uniform time meshes and establish global-in-time convergence theory, or construct numerical schemes for TFDDEs on uniform time meshes and establish pointwise-in-time convergence theory. For
the problem (\ref{equ-1.1})--(\ref{equ-1.3}) under the regularity (\ref{equ-1.4})--(\ref{equ-1.5}), the available techniques for treating nonlinear terms, as well as the techniques used in Ref. \cite{Bu2025Finite} to construct numerical schemes and establish the corresponding global temporal convergence theory, can evidently be extended trivially to the present problem, and this extension poses virtually no difficulty.
In contrast, however, for problems (\ref{equ-1.1})--(\ref{equ-1.3}) with regularity assumptions (\ref{equ-1.4})--(\ref{equ-1.5}), the construction of numerical schemes based on the uniform time meshes and the establishment of the corresponding pointwise temporal error estimates are still substantially constrained. Despite the existence of some works such as fractional equations without delay \cite{Liao2018Sharp,Li2021Sharp,Kelly2026Pointwise} and fractional equations involving delay \cite{Peng2025Pointwise,Bu2025Local,Bu2025Grunwald,Bu2025Finite}, none of these methods and techniques can be directly employed to address this problem. Therefore, this paper aims to tackle this substantial challenge.

The main contributions of this work are twofold:

$\bullet$ To derive local temporal error estimates for the numerical scheme of time-fractional diffusion equations on uniform time meshes, a feasible strategy is to formulate the numerical scheme in matrix form and iterate it recursively. The main difficulty of this strategy lies in computing the $n$-th power of a square matrix. So far, we have extended this strategy from time-fractional diffusion problems without delay (see, e.g., \cite{Li2021Sharp}) to those with constant time delay (see, e.g., \cite{Bu2025Local,Bu2025Grunwald,Bu2025Finite,Bu2026FiniteL}). However, when applying this strategy directly to problem (\ref{equ-1.1})--(\ref{equ-1.3}), the nonlinear term couples the current and delayed values, making the computation of the
$n$-th power of the resulting matrix extremely complicated and analytically prohibitive. Therefore, rather than following the original idea directly, we decompose the matrix associated with the matrix form of the designed numerical scheme and construct a novel matrix formulation. This simplifies the analysis of the $n$-th power of the new matrix and streamlines the subsequent stability and convergence analysis of the numerical scheme.

$\bullet$ Compared with \cite{Bu2025Grunwald,Bu2025Finite}, the nonlinear term involving in this paper couples the current and delayed values, and we introduce a more general regularity assumption on the exact solution. Consequently, the analysis of the local truncation error estimates becomes more complicated for both the fractional rectangular formula of the Riemann–Liouville fractional integral of the nonlinear term and the L1 formula for the Caputo derivative. In this paper, we derive these local truncation errors and use them to establish local temporal error estimates for the numerical scheme. In particular, the resulting convergence result shows that the present convergence result generalizes the uniform temporal mesh case in \cite{Bu2025Finite}, and reduces to the result in \cite{Bu2025Finite} when $\sigma_1=\alpha.$

The structure of the remainder of this paper is organized as follows. In Section \ref{sec-2}, a fully discrete finite element scheme is constructed, and the local truncation error analysis of the L1 formula and the fractional left rectangular rule are presented.
Based on the uniform time meshes, the stability and local temporal error estimates for the developed numerical scheme are established in Section \ref{sec-3}. Finally, several numerical experiments are presented in Section \ref{sec-5}, and conclusions are given in Section \ref{sec-6}.

\textbf{Notation.} Similar to Refs. \cite{Tan2022L1,Bu2025Finite},
throughout this paper, $C$ is denoted as a generic positive constant, and $x \lesssim y$, $x \simeq y$ denote $x \leq C y$ and $x \lesssim y$, $ y \lesssim x$, respectively.

\section{Numerical scheme}\label{sec-2}
In order to construct numerical scheme, we introduce discretizations of two time-fractional operators firstly.
To discretize the temporal interval $[-\tau, K\tau]$, we adopt a uniform time mesh with step-size $\rho = \frac{\tau}{N}$, $N \ge 1$. Let $t_n = n\rho$, $u^n=u(x,t_n)$ and $\nabla_tu^n=u^n-u^{n-1}, -N \leq n\leq KN$. According to \cite{Li2019Theory}, denote the fractional left rectangle rule of $_0I_t^\alpha f(x,t,u(x,t),u(x,t-\tau))|_{t=t_n}$ by
\begin{equation}\label{zuojuxin}
    \mathcal{J}^{1-\alpha}f^n=\sum_{k=1}^n\rho \varsigma_{n-k}f^{k-1},
\end{equation}
and the L1 approximation of ${}_0^CD_t^\alpha u|_{t=t_n}$ by
\begin{equation}\label{caputo}
    \mathcal{D}^{\alpha}u^n=\sum_{k=1}^n \varsigma_{n-k}\nabla_tu^k,
\end{equation}
where $1 \leq n \leq KN$, ${}_0^CD_t^\alpha u:= {}_0 I^{\alpha}_t\partial_tu$ is the Caputo fractional derivative, and the coefficient $ \varsigma_{k}$ is given by
\begin{equation}
     \varsigma_{k}=[\omega_{2-\alpha}(t_{k+1})-\omega_{2-\alpha}(t_{k})]/{\rho}.
\end{equation}

Based on the Lipschitz condition (\ref{Lipschitz condition}) and the regularity conditions (\ref{equ-1.4})--(\ref{equ-1.5}), we investigate the local truncation errors of the fractional left rectangle formula (\ref{zuojuxin}) and the L1 approximation (\ref{caputo}), and use the shorthand notation $u(t)$ for $u(x,t)$ in the subsequent discussion whenever no ambiguity arises. First, we state the following local truncation error result of the fractional left rectangle formula (\ref{zuojuxin}).

\newtheorem{lem}{Lemma}[section]
\begin{lem}\label{lem-2.1}
Assume that $u$ satisfies the regularity of (\ref{equ-1.4})--(\ref{equ-1.5}) and $\partial_t\phi(x,\cdot) \in L^{\infty}[-\tau, 0]$ for each fixed $x$. Under the uniform time meshes and for any given $x \in \Omega,$ one has
    \begin{equation} \label{equ-2.1}
        |( \mathcal{J}^{1-\alpha} - {}_{0}I_{t}^{1-\alpha})f^n| \lesssim
        \left\{
        \begin{array}{ll}
        \rho t_n^{\min\{\sigma_1-\alpha, 1-\alpha\}}, &\quad 1 \leq n \leq N, \\[10pt]
         \rho\left(1+(t_n-\tau)^{\sigma_1-\alpha}\right), &\quad N+1 \leq n \leq KN.
        \end{array}
        \right.
    \end{equation}
\end{lem}

\noindent\textbf{Proof.} We first discuss the case $n \geq N+1$. Define piecewise function $h_1(t), 0\leq t\leq K\tau$ such that
\begin{equation*}
     h_1(t)=f(x,t,u,u(t-\tau))- f(x, t_{k-1}, u^{k-1}, u^{k-1-N})\ \text{for}\ t \in(t_{k-1},t_k].
\end{equation*}
When $t \in (0,t_1]$, according to the Lipschitz condition (\ref{Lipschitz condition}), the Lagrange mean value theorem and the regularity assumputions (\ref{equ-1.4})--(\ref{equ-1.5}), we have
\begin{equation}\label{equ-2.2}
\begin{aligned}
|h_1(t)| &\leq c_1|u(t)-u(0)|+c_2|u(t-\tau)-u(-\tau)|+c_3|t-0|\\
&\lesssim \left|\int_0^t\partial_su(s)ds\right|+|t \partial_t u(\gamma_1-\tau)|+t \\
&\lesssim t^{\min\{1,\sigma_1\}}+\rho(\partial_t u(\gamma_1-\tau)+1), \quad \gamma_1 \in (0, t_1),
\end{aligned}
\end{equation}
where $\partial_tu(\gamma_k-\tau):= \partial_tu|_{t=\gamma_k-\tau}$.
Similarly, when $t \in (t_{k-1},t_k], k \geq 2$, if $k\neq N+1$, then it yields
\begin{equation}\label{equ-2.3}
    |h_1(t)| \lesssim \rho(\partial_tu(\xi_k)+\partial_tu(\gamma_k-\tau)+1), \quad \xi_k,\gamma_k \in(t_{k-1},t_k);
\end{equation}
and if $k= N+1$, then it leads to
\begin{equation}\label{equ-2.5}
    \begin{aligned}
        |h_1(t)|&\leq c_1|u(t)-u(\tau)|+c_2|u(t-\tau)-u(0)|+c_3|t-t_{N}|\\
        &\lesssim \left|\int_\tau^t \partial_su(s) ds\right|+\left|\int_0^{t-\tau}\partial_su(s) ds\right|+(t-\tau) \\
        &\lesssim (t-\tau)^{\min\{1,\sigma_1\}}.
    \end{aligned}
\end{equation}

Now, we split $|( \mathcal{J}^{1-\alpha} - {}_{0}I_{t}^{1-\alpha})f^n|$ into the following four parts
\begin{equation}\label{equ-2.6}
\begin{aligned}
    |( \mathcal{J}^{1-\alpha} - {}_{0}I_{t}^{1-\alpha})f^n|
    &=\left|\sum_{k=1}^n \int_{t_{k-1}}^{t_k} \omega_{1-\alpha}(t_n-t)\,h_1(t)\,dt\right| \\
    &\lesssim\, \left(\int_0^{t_1} + \sum_{k=2}^{N}\int_{t_{k-1}}^{t_k} + \int_{t_{N}}^{t_{N+1}} + \sum_{k=N+2}^n\int_{t_{k-1}}^{t_k}\right) (t_n-t)^{-\alpha}|h_1(t)|\,dt \\
    &:=\, \text{I} + \text{II} + \text{III} + \text{IV}.
\end{aligned}
\end{equation}
Based on $\partial_t\phi(x,\cdot) \in L^{\infty}[-\tau, 0]$ for each fixed $x$, (\ref{equ-2.2})--(\ref{equ-2.3}) and $\xi_k \simeq t$ for $\xi_k, t \in (t_{k-1}, t_k)$, $\text{I}$ and $\text{II}$ have the following estimates
\begin{equation} \label{equ-2.8}
    \text{I} \lesssim t_n^{-\alpha}\int_0^{t_1}t^{\min\{1,\sigma_1\}}dt +\rho \int_0^{t_1}(t_n-t)^{-\alpha}dt
    \lesssim \rho^{\min\{2 ,\ \sigma_1+1 \}},
\end{equation}
and
\begin{equation} \label{equ-2.9}
\begin{aligned}
    \text{II} &\lesssim \rho \sum_{k=2}^{N}\int_{t_{k-1}}^{t_k}(t_n-t)^{-\alpha}(t^{\sigma_1-1}+1)dt\\
    &\lesssim \rho t_n^{\sigma_1-\alpha}\int_0^{t_n}\Big(1-\frac{t}{t_n}\Big)^{-\alpha}\Big(\frac{t}{t_n}\Big)^{\sigma_1-1}d\Big(\frac{t}{t_n}\Big)+{\rho t_n^{1-\alpha}}\\
    &\lesssim \rho.
    \end{aligned}
\end{equation}
For $\text{III}$, observing that $t\in(t_{N},t_{N+1})$ and $\frac{t_n-\tau}{t_{N+1}-\tau} \leq \frac{t_n-t}{t_{N+1}-t}$, it follows from (\ref{equ-2.5}) that
\begin{equation} \label{equ-2.10}
    \text{III} \lesssim (t_n-\tau)^{-\alpha}\rho^{\alpha} \int_{t_{N}}^{t_{N+1}}(t_{N+1}-t)^{-\alpha} (t-\tau)^{\min\{1,\sigma_1\}}dt
    \lesssim \rho^{\min\{2,\sigma_1+1\}}(t_n-\tau)^{-\alpha}.
\end{equation}
Note that $k \geq N+2$. If $\sigma_1 \in (0,1)$, based on $(t_{k-1}-\tau)^{1-\sigma_1}\sup\limits_{t \in (t_{k-1}, t_k)}|\partial_tu(t-\tau)| \lesssim 1$ and $t_{k-1}^{1-\sigma_1}\sup\limits_{t \in (t_{k-1}, t_k)}|\partial_tu(t)| \lesssim 1$, then (\ref{equ-2.3}) implies
\begin{equation}\label{equ-2.11}
\begin{aligned}
    \text{IV} \lesssim& \, \rho\sum_{k=N+2}^n\left[\int_{t_{k-1}}^{t_k}(t_n-t)^{-\alpha}  \big(t^{\sigma_1-1} + 1\big) dt+\int_{t_{k-1}}^{t_k}(t_n-t)^{-\alpha}  (t-\tau)^{\sigma_1-1} dt\right] \\
    \lesssim& \, \rho
        + \rho(t_n-\tau)^{\sigma_1-\alpha} \int_{t_{N+1}}^{t_n}\Big(1-\frac{t-\tau}{t_n-\tau}\Big)^{-\alpha}\Big(\frac{t-\tau}{t_n-\tau}\Big)^{\sigma_1-1}d\Big(\frac{t-\tau}{t_n-\tau}\Big) \\
    \lesssim& \, \rho\left(1+(t_n-\tau)^{\sigma_1-\alpha}\right);
\end{aligned}
\end{equation}
and if $\sigma_1 \in (1,2)$, then the fact $\sup\limits_{t \in (t_{k-1}, t_k)}(|\partial_tu(t-\tau)| + |\partial_tu(t)|) \lesssim 1$ leads to
\begin{equation} \label{equ-2.111}
    \text{IV} \lesssim \sum_{k=N+2}^{n} \int_{t_{k-1}}^{t_k} (t_n-t)^{-\alpha} \rho \, dt \lesssim \rho.
\end{equation}
Hence, combining (\ref{equ-2.11}) and (\ref{equ-2.111}), we know that
\begin{equation}\label{equ-2.112}
    \text{IV} \lesssim \rho\left(1+(t_n-\tau)^{\sigma_1-\alpha}\right).
\end{equation}

From the above estimates (\ref{equ-2.8})--(\ref{equ-2.10}) and (\ref{equ-2.112}), it can be concluded that, for $ n \geq N+1 $, (\ref{equ-2.6}) can be bounded as
\begin{equation}\label{equ-2.12}
    |( \mathcal{J}^{1-\alpha} - {}_{0}I_{t}^{1-\alpha})f^n| \lesssim \rho\left(1+(t_n-\tau)^{\sigma_1-\alpha}\right).
\end{equation}
Furthermore, for $1\leq n\leq N$, the decomposition in (\ref{equ-2.6}) reduces to the first two terms, with the upper summation limit in the second term replaced by $n$. By applying similar arguments to those used in deriving (\ref{equ-2.8}) and (\ref{equ-2.9}), we can easily obtain
\begin{equation} \label{equ-2.13}
    |( \mathcal{J}^{1-\alpha} - {}_{0}I_{t}^{1-\alpha})f^n| \lesssim \rho t_n^{\min\{\sigma_1-\alpha, 1-\alpha\}}.
\end{equation}
The combination of (\ref{equ-2.12}) and (\ref{equ-2.13}) indicates that (\ref{equ-2.1}) holds.
$\quad\Box$

Next, we present the local truncation error estimate of the L1 approximation (\ref{caputo}).
\begin{lem} \label{lem-2.2}
Assume that $u$ satisfies the regularity of (\ref{equ-1.4})--(\ref{equ-1.5}). Under the uniform time mesh, for any given $x \in \Omega$, we have
\begin{equation}\label{equ-2.130}
|(\mathcal{D}^{\alpha} - {}_0^C D_t^\alpha)u^n| \lesssim
\left\{
\begin{array}{ll}
    \displaystyle \Big(\frac{\rho}{t_n}\Big)^{\min \{2-\alpha, \ \sigma_1+1\}} t_n^{\sigma_1-\alpha}, & 1 \le n \le N, \\[10pt]
    \displaystyle \rho^{\min\{2-\alpha, \ \sigma_1+1\}} +\rho^{\min\{2,\sigma_2+1\}}(t_n-\tau)^{-\alpha} \\
    \quad + \rho^{2-\alpha}(t_n-\tau)^{\min\{0, \ \sigma_2-1\}},
     & N+1 \le n \le KN.
\end{array}
\right.
\end{equation}
\end{lem}
\noindent\textbf{Proof.} The proof proceeds in an analogous manner to that of Lemma \ref{lem-2.1}.
First, for $N+1\leq n \leq KN$, we introduce a piecewise linear function $u_L(t), \tau\leq t\leq K\tau$ such that it is the linear Lagrange interpolation function of $u(t)$ on each time interval $[t_{k-1}, t_k]$, $k \geq 1$, and denote the interpolation error by $h_2(t) := u(t) - u_L(t) = \int_{t_k}^t (\partial_s u(s) - \frac{\nabla_t u^k}{\rho})ds$ for $t \in (t_{k-1},t_k]$. Integrating by parts, the truncation error $|(\mathcal{D}^\alpha - {}_0^C D_t^\alpha)u^n|$ can be split into three parts similarly to (\ref{equ-2.6}) by replacing $\omega_{1-\alpha}(t_n-t)$ and $h_1(t)$ with $\partial_t\omega_{1-\alpha}(t_n-t)$ and $h_2(t)$, respectively
\begin{equation}\label{equ-2.14}
\begin{aligned}
    |(\mathcal{D}^{\alpha} - {}_0^C D_t^\alpha)u^n|
    =&\, \left|\sum_{k=1}^n \int_{t_{k-1}}^{t_k} \partial_t\omega_{1-\alpha}(t_n-t)\,h_2(t)\,dt\right| \\
    \lesssim&\, \left(\sum_{k=1}^2 \int_{t_{(k-1)N}}^{t_{(k-1)N+1}} + \sum_{k=2}^{N}\int_{t_{k-1}}^{t_k} + \sum_{k=N+2}^n\int_{t_{k-1}}^{t_k}\right) (t_n-t)^{-\alpha-1}|h_2(t)|\,dt \\
    :=&\, \text{V} + \text{VI} + \text{VII}.
\end{aligned}
\end{equation}

Now, we estimate $\text{V}$, $\text{VI}$, and $\text{VII}$ term by term.
For $\text{V}$, we firstly analyze the error $|\partial_t u(t) - \frac{\nabla_t u^1}{\rho}|$.
When $0<\sigma_1<1$, since $|\frac{\nabla_t u^1}{\rho}| \le \frac{1}{\rho}\int_0^{t_1}|\partial_\xi u(\xi)|d\xi \lesssim \rho^{\sigma_1-1}$, applying (\ref{equ-1.4}) directly gives $|\partial_t u(t) - \frac{\nabla_t u^1}{\rho}| \lesssim t^{\sigma_1-1} + \rho^{\sigma_1-1} \lesssim t^{\sigma_1-1}$ and $|h_2(t)|\lesssim (t_1-t)t^{\sigma_1-1}$.
When $1<\sigma_1<2$, noting that the error $|\partial_t u(t) - \frac{\nabla_t u^1}{\rho}|$ can be expressed as
\begin{equation*}
    \Big|\partial_t u(t)-\frac{\nabla_t u^1}{\rho}\Big| \le \frac{1}{\rho}\int_0^{\rho}|\partial_t u(t)-\partial_\xi u(\xi)|d\xi \le \frac{1}{\rho}\int_0^{\rho}\int_{\min\{t,\xi\}}^{\max\{t,\xi\}}|\partial_\eta^2 u(\eta)|d\eta d\xi,
\end{equation*}
substituting the regularity condition (\ref{equ-1.4}) into the above integrand immediately yields $|\partial_t u(t)-\frac{\nabla_t u^1}{\rho}|\lesssim \rho^{\sigma_1-1}$ and
$|h_2(t)|\lesssim (t_1-t)\rho^{\sigma_1-1}$.
By employing these pointwise bounds of $h_2(t)$ and using the fact $t_n - t \ge t_n(1 - t/\rho)$, a direct integration yields $\int_0^{t_1}(t_n-t)^{-\alpha-1}|h_2(t)|dt \lesssim \rho^{\sigma_1+1}t_n^{-\alpha-1}$. For $t \in (t_{N},t_{N+1}]$, Taylor's expansion with (\ref{equ-1.5}) shows that $|h_2(t)| \lesssim (t_{N+1}-t)\rho^{\min\{1,\sigma_2\}}$,
which further yields $\int_{t_N}^{t_{N+1}}(t_n-t)^{-\alpha-1}|h_2(t)|dt \lesssim\rho^{\min\{2,\sigma_2+1\}}(t_n-\tau)^{-\alpha}$. Consequently, combining the estimates on these two subintervals gives $\text{V} \lesssim \rho^{\sigma_1+1}t_n^{-\alpha-1} + \rho^{\min\{2,\sigma_2+1\}}(t_n-\tau)^{-\alpha}$.

When $t \in [t_{k-1},t_k]$ with $k \neq 1, N+1$, Lagrange's mean value theorem gives $|\partial_s u(s) - \frac{\nabla_t u^k}{\rho}| \leq \rho |\partial_t^2 u(\xi_k)|$ with $\xi_k \in (t_{k-1},t_k)$, which immediately yields $|h_2(t)| \leq \rho(t_k-t)|\partial_t^2 u(\xi_k)|$.
In order to estimate $\text{VI}$ and $\text{VII}$, we
recall two useful inequalities \cite{Tan2022L1, Bu2025Finite}
\begin{equation*}
    \int_{t_1}^{t_{N}} (t_n-t)^{-\alpha-1}t^{-\alpha-1}dt \lesssim \rho^{-\alpha}t_n^{-\alpha-1}, \quad \int_{t_{N+1}}^{t_n} (t_n-t)^{-\alpha-1}(t-\tau)^{-\alpha-1} \min\Big\{1,\frac{t_n-t}{\rho}\Big\}dt \lesssim \rho^{-\alpha}(t_n-\tau)^{-\alpha-1}.
\end{equation*}
Now, we firstly consider $\text{VI}$. When $t\in[t_{k-1},t_k]$, $2 \leq k \leq N$, since $t_k-t \leq \rho$, we have $|h_2(t)| \leq \rho^2 |\partial_t^2 u(\xi_k)|\lesssim t^{-\alpha-1}\max_{1 \leq k \leq N}\{\rho^2 t_k^{\alpha+1}|\partial_t^2 u(\xi_k)|\}$.
From (\ref{equ-1.4}), we know that the maximum of $\rho^2 t_k^{\alpha+1}|\partial_t^2 u(\xi_k)|$, $1\leq k\leq N$ is $\rho^2$ when $\sigma_1+\alpha-1 \geq 0$, and is $\rho^{\sigma_1+\alpha+1}$ when $\sigma_1+\alpha-1 < 0$. These discussions are sufficient to determine the bounds on $h_2(t).$ Therefore, replacing $h_2(t)$ by the obtained bounds and employing the above first useful inequality directly yields $\text{VI} \lesssim \rho^{\min\{2-\alpha, \ \sigma_1+1\}}$.
Similarly, when $t\in[t_{k-1},t_k]$, $N+2 \leq k \leq n$, one has $|h_2(t)| \leq \rho^2 \min\{1,(t_n-t)/\rho\} |\partial_t^2 u(\xi_k)|\lesssim (t-\tau)^{-\alpha-1}\min\{1,(t_n-t)/\rho\}\max_{N+1 \leq k \leq n}\{\rho^2 (t_k-\tau)^{\alpha+1}|\partial_t^2 u(\xi_k)|\}$. It follows from
(\ref{equ-1.5}) that the maximum of $\rho^2 (t_k-\tau)^{\alpha+1}|\partial_t^2 u(\xi_k)|$
is  $\rho^2(t_n-\tau)^{\alpha+\sigma_2}$. Thus, combining these results and the above second useful inequality, it leads to $\text{VII} \lesssim \rho^{2-\alpha}(t_n-\tau)^{\min\{0,\sigma_2-1\}}$.

For $N+1 \le n \le KN$, by combining the estimates of $\text{V}$, $\text{VI}$, and $\text{VII}$, it clearly yields (\ref{equ-2.130}). Moreover, for $1\leq n\leq N$, the decomposition in (\ref{equ-2.14}) reduces to the sum of the integrals from $t_{k-1}$ to $t_k$, for $k=2,3,\cdots,n$ with $n\leq N$. By using the same arguments as those for estimating the first integral in $\text{V}$ and $\text{VI}$, we can obtain the desired bound in (\ref{equ-2.130}) immediately.
$\quad\Box$

Now we construct the fully discrete finite element scheme of (\ref{equ-2.1.0}).
Let $S_h$ be a continuous piecewise linear finite element subspace of $H_0^1(\Omega)$ based on a quasi-uniform mesh of $\Omega$ with maximum diameter $h$, and define $(u,v)=\int_{\Omega}uvdx,\|u\|=(u,v)^{\frac{1}{2}}$. Analogously to \cite{Bu2025Grunwald,Bu2025Finite}, (\ref{equ-1.1}) can be rewritten as
\begin{equation}\label{equ-2.1.0}
    {}_0^C D_t^\alpha u(x,t)= p\Delta u(x,t)+{}_0 I_t^{1-\alpha}f(x,t,u(x,t),u(x,t-\tau)), \quad (x,t)\in \Omega_K.
\end{equation}
Under the uniform time mesh, from (\ref{zuojuxin}), (\ref{caputo}) and (\ref{equ-2.1.0}), we obtain the following fully discrete finite element scheme: find $u_h^n \in S_h$ such that
\begin{equation}\label{equ-discrete}
    (\mathcal{D}^{\alpha}u_h^n,v_h)+\mathcal{B}(u_h^n,v_h)=(\mathcal{J}^{1-\alpha}(f(x,t_n,u_h^n,u_h^{n-N})),v_h), \quad \forall v_h \in S_h,
\end{equation}
where the initial data $\{u_h^n\}_{n=-N}^0$ with $u_h^{n}=\phi_h^{n}\in S_h$ are chosen so that each $\phi_h^{n}$ is a suitable approximation of $\phi(x,t_{n})$ and $ \mathcal{B}(u,v):=(\frac{du}{dx},\frac{dv}{dx})$ which is a bilinear form satisfying the following property
\begin{equation}\label{shuangxianxing}
    \|u\|^2_{H_0^1(0,L)} \lesssim \mathcal{B}(u,v).
\end{equation}

\section{Stability and convergence}\label{sec-3}
Define ${P_k}, {k=0},1,\dots$ by \cite{Liao2018Sharp,Li2021Sharp,Bu2025Local}
\begin{equation}\label{equ-3.1.0}
    P_0={1}/{\varsigma_0},\quad P_{k}=\sum_{i=1}^kP_{k-i}(\varsigma_{i-1}-\varsigma_{i})/{\varsigma_0}.
\end{equation}
Then
we have the following conclusion.
\begin{lem}\label{lem:3.1}(\cite{Liao2018Sharp,Li2021Sharp,Bu2025Local})
    For ${P_k}, {k=0},1,\dots$ defined by (\ref{equ-3.1.0}), one has
   \begin{enumerate}[(i)]
    \item \begin{equation*}
      \sum_{i=1}^n P_{n-i} \leq \omega_{1+\alpha}(t_n), \quad
      \sum_{i=k}^n P_{n-i}\varsigma_{i-k} = 1, \quad 1 \leq k \leq n,
    \end{equation*}
    \item \begin{equation*}
    \sum_{i=vN+1}^n P_{n-i}(i-vN)^{-\Upsilon} \lesssim \Gamma(2-\alpha) \rho^{\alpha} K_{\Upsilon,n}(n-vN)^{\alpha-1}, \quad \Upsilon \geq 1,
    \end{equation*}
    \item \begin{equation*}
    \frac{1}{\Gamma(1-\Upsilon)} \sum_{i=vN+1}^n P_{n-i} (i-vN)^{-\Upsilon} \lesssim \dfrac{\Gamma(2-\alpha) \rho^\alpha}{\Gamma(1-\Upsilon+\alpha)} (n-vN)^{\alpha-\Upsilon}, \quad \Upsilon < 1,
    \end{equation*}
\end{enumerate}
    where $(j-1)N \leq n \leq  jN$, $v=0,1,2,\dots,j-1$, $1 \leq j \leq K,$ and $K_{\Upsilon,n}=
    \begin{cases}
    1+\dfrac{1-n^{1-\Upsilon}}{\Upsilon-1}, & \Upsilon \neq 1, \\
    1+\ln n, & \Upsilon = 1,
    \end{cases}$ is a strictly decreasing function about $\Upsilon$ and then has $\lim\limits_{\Upsilon \to 1} K_{\Upsilon,n}=K_{1,n}$ for each $n$.
\end{lem}

In order to investigate the stability and convergence, we introduce the following two matrices
\[
\mathcal{H_{\text{1}}}=c_1\rho \begin{pmatrix}
0 & 1 & 1 & \cdots & 1 \\
0 & 0 & 1 & \cdots & 1 \\
\vdots & \vdots & \vdots & \ddots  & \vdots \\
0 & 0 & 0 & \cdots & 1 \\
0 & 0 & 0 & \cdots & 0
\end{pmatrix}_{n\times n}, \quad
\mathcal{H_{\text{2}}} = c_2\rho \begin{pmatrix}
\mathcal{O}_{(n-N) \times (N)} & \mathcal{U}_{(n-N) \times (n-N)} \\
\mathcal{O}_{(N) \times (N)} & \mathcal{O}_{(N)\times (n-N)}
\end{pmatrix},
\]
where $\mathcal{O}_{I \times J}$ represents a zero matrix with \textit{I} rows and \textit{J} columns, and $\mathcal{U}_{(n-N) \times (n-N)}$ is an upper triangular matrix whose component $\tilde{u}_{kl}$ satisfies $\tilde{u}_{kl}=1$ for $k \leq l$.
Define $\mathcal{H}=(\mathcal{I}-\mathcal{H_{\text{1}}})^{-1}\mathcal{H_{\text{2}}}$, based on the definition of $\mathcal{H_{\text{2}}}$ and the fact that $(\mathcal{I}-\mathcal{H_{\text{1}}})^{-1}$ is a unit upper triangular matrix, it can be readily derived that $\mathcal{H}^q=\mathcal{O}$ for all $q \geq j, (j-1)N+1 \leq n \leq  jN$.
We now state a useful property of matrix $\mathcal{H}$.

\begin{lem}\label{lem:3.2}
    For $(j-1)N+1 \leq n \leq jN$, $j=2,3,\dots,K$, let $\mathcal{A}=[\underbrace{1,\, 1,\, \dots,\, 1}_{n}]^T$ and $\chi_v^{(q)}$ be the $v$-th element of matrix $\mathcal{H}^q(\mathcal{I}-\mathcal{H_{\text{1}}})^{-1} \mathcal{A}$, $q=0,1,2,\dots,j-1$, it has the following estimates
    \begin{equation}\label{equ-3.33}
        \chi_{k}^{(q)} >\chi_{k+1}^{(q)} >0, k=1,2,\dots,n-qN-1, \ \text{and} \ \chi_1^{(q)} \lesssim 1.
    \end{equation}
\end{lem}

\noindent\textbf{Proof.} Denote $V_a=\mathcal{H}^a(\mathcal{I}-\mathcal{H_{\text{1}}})^{-1} \mathcal{A}$ and $\mathcal{W}^{(a+1)}=\mathcal{H_{\text{2}}}V_a$, where $\mathcal{W}_k^{(a+1)}$ represents the $k$-th element of $\mathcal{W}^{(a+1)}$.
When $a=0$, since $V_0=(\mathcal{I}-\mathcal{H_{\text{1}}})^{-1} \mathcal{A}$, the $k$-th element of $V_0$ can be easily deduced from simple calculations that
\begin{equation}\label{equ-3.19}
    \chi_k^{(0)}=(1+c_1 \rho)^{n-k}.
\end{equation}
Based on the properties of the power series expansion of $1+x \leq e^x$, it
further yields
\begin{equation*}
    \chi_1^{(0)}=(1+c_1 \rho)^{n-1} \leq e^{c_1(t_{n-1})} \lesssim 1.
\end{equation*}
When $a=1$, from $\mathcal{W}^{(1)}=\mathcal{H_{\text{2}}}V_0$, $V_0=[\chi_1^{(0)},\chi_2^{(0)},\dots,\chi_n^{(0)}]^T$ and the definition of $\mathcal{H_{\text{2}}}$, we obtain
\begin{equation}\label{equ-3.2}
    \mathcal{W}_k^{(1)} = c_2 \rho \sum_{m=k+N}^{n} \chi_m^{(0)} \quad \text{and} \quad \mathcal{W}_{k+1}^{(1)} = c_2 \rho  \sum\limits_{m=k+N+1}^{n} \chi_m^{(0)}.
\end{equation}
In view of $ c_1 \rho >0 $, $ c_2 \rho >0 $  and  $ \chi_{k+N}^{(0)} > 0 $, $\mathcal{W}_k^{(1)}$ has the following property
\begin{equation*}
    \mathcal{W}_k^{(1)}-\mathcal{W}_{k+1}^{(1)}=c_2 \rho\chi_{k+N}^{(0)}>0.
\end{equation*}
Noting that $V_1=(\mathcal{I}-\mathcal{H_{\text{1}}})^{-1}\mathcal{W}^{(1)}$, repeating a similar operation to the above can write the $k$-th element of $V_1$ as
\begin{equation}\label{equ-3.3}
    \chi_k^{(1)}=\mathcal{W}_k^{(1)}+c_1 \rho \sum_{i=k+1}^{n}(1+c_1 \rho)^{i-k-1}\mathcal{W}_i^{(1)}.
\end{equation}
Therefore, it follows from (\ref{equ-3.3}) that
\begin{equation*}
\begin{aligned}
    \chi_k^{(1)}&=\mathcal{W}_k^{(1)}+c_1 \rho \chi_{k+1}^{(1)}+c_1 \rho\sum_{i=k+2}^{n}(1+c_1 \rho)^{i-k-2}\mathcal{W}_i^{(1)} \\
    &=\mathcal{W}_k^{(1)}-\mathcal{W}_{k+1}^{(1)}+(1+c_1 \rho)\chi_{k+1}^{(1)},
\end{aligned}
\end{equation*}
which implies $\chi_k^{(1)} > \chi_{k+1}^{(1)} > 0$ because $c_1\rho >0$ and $\mathcal{W}_k^{(1)}-\mathcal{W}_{k+1}^{(1)}>0$.
In addition, from (\ref{equ-3.19}) and (\ref{equ-3.2}), $\mathcal{W}_k^{(1)}$ can be bounded by
\begin{equation*}
    \mathcal{W}_k^{(1)} = c_2 \rho \sum_{m=k+N}^{n} (1+c_1 \rho)^{n-m} = \frac{c_2}{c_1} \left[(1+c_1\rho)^{n-k-N+1}-1\right]\ \text{for}\  1 \leq k \leq n-N,
\end{equation*}
and when $k \geq n-N+1$, $m > n$, it implies that $\mathcal{W}_k^{(1)} = 0$. So, by (\ref{equ-3.3}), we establish the estimates for the $k$-th element of $V_1$ as follows
\begin{equation}\label{11.17e1}
\begin{aligned}
    \chi_k^{(1)} &= \mathcal{W}_k^{(1)} + c_1 \rho\sum_{i=k+1}^{n-N}(1+c_1 \rho)^{i-k-1}\left[c_2 \rho \frac{(1+c_1\rho)^{n-i-N+1}-1}{c_1\rho}\right] \\
    &= \frac{c_2}{c_1} [(1+c_1\rho)^{n-k-N+1}-1] + c_2 \rho\sum_{i=k+1}^{n-N}\big[(1+c_1 \rho)^{n-N-k} - (1+c_1\rho)^{i-k-1}\big] \\
    &= c_2 t_{n-N-k+1} (1+c_1\rho)^{n-N-k} \\
    &\leq c_2 t_{n-N-k+1} e^{c_1t_{n-N-k}},
\end{aligned}
\end{equation}
which implies $\chi_1^{(1)} \leq c_2 t_{n-N} e^{c_1 t_{n-N-1}} \lesssim 1$.

Now, we assume that, when $q\geq 1$, the $m$-th element of $V_{q-1}$ holds
\begin{equation*}
    \chi_m^{(q-1)} \leq c_2^{q-1} t_{n-(q-1)N-m+1}^{q-1} (1+c_1\rho)^{n-(q-1)N-m} \  \text{for}\  1 \leq m \leq n-(q-1)N,
\end{equation*}
and $\chi_m^{(q-1)} = 0$ for $m \geq n-(q-1)N+1$. On the basis of $V_{q-1}=[\chi_1^{(q-1)},\chi_2^{(q-1)},\dots,\chi_{n-(q-1)N}^{(q-1)}]^T$, the definition of $\mathcal{H_{\text{2}}}$ and $\mathcal{W}^{(q)}=\mathcal{H_{\text{2}}}V_{q-1}$, the $k$-th element of $\mathcal{W}^{(q)}$ satisfies
\begin{equation}\label{11.17e3}
    \mathcal{W}^{(q)}_k=c_2 \rho \sum_{m=k+N}^{n} \chi_m^{(q-1)},
\end{equation}
which is equal to $0$ for $k \geq n-qN+1$, and can be bounded by
\begin{equation*}
\begin{aligned}
    \mathcal{W}^{(q)}_k &=c_2^q \rho \sum_{m=k+N}^{n-(q-1)N}t_{n-(q-1)N-m+1}^{q-1}(1+c_1\rho)^{n-(q-1)N-m} \\
    &\leq c_2^q t_{n-qN-k+1}^{q-1}\rho \sum_{m=k+N}^{n-(q-1)N}(1+c_1\rho)^{n-(q-1)N-m} \\
    &= \frac{c_2^q}{c_1} t_{n-qN-k+1}^{q-1}\left[(1+c_1\rho)^{n-qN-k+1}-1\right],
\end{aligned}
\end{equation*}
for $1 \leq k \leq n-qN$. Since $V_q=(\mathcal{I}-\mathcal{H_{\text{1}}})^{-1}\mathcal{W}^{(q)}$, following a derivation procedure analogous to that used to obtain Eq. (\ref{equ-3.3}), we can write the $k$-th element of $V_q$ as
\begin{equation*}
    \chi_k^{(q)}=\mathcal{W}_k^{(q)}+c_1 \rho \sum_{i=k+1}^{n}(1+c_1 \rho)^{i-k-1}\mathcal{W}_i^{(q)}.
\end{equation*}
Therefore, the above results imply that
\begin{equation}\label{11.17e4}
    \chi_k^{(q)}=\mathcal{W}_k^{(q)}-\mathcal{W}_{k+1}^{(q)}+(1+c_1 \rho)\chi_{k+1}^{(q)},
\end{equation}
and $\chi_k^{(q)}$ can be estimated as
\begin{equation*}
\begin{aligned}
    \chi_k^{(q)} &\leq \mathcal{W}^{(q)}_k+c_1 \rho \sum_{i=k+1}^{n-qN}(1+c_1 \rho)^{i-k-1}\left[c_2^q t_{n-qN-i+1}^{q-1}\rho \frac{(1+c_1\rho)^{n-qN-i+1}-1}{c_1\rho}\right] \\
    &\leq \frac{c_2^q}{c_1} t_{n-qN-k+1}^{q-1}\left[(1+c_1\rho)^{n-qN-k+1}-1\right] \\
    &\quad + c_2^q t_{n-qN-k+1}^{q-1}(1+c_1\rho)^{n-qN-k}\left(n-qN-k\right)\rho - \frac{c_2^q}{c_1} t_{n-qN-k+1}^{q-1}\left[(1+c_1\rho)^{n-qN-k}-1\right] \\
    &= c_2^q t_{n-qN-k+1}^q (1+c_1\rho)^{n-qN-k} \\
    &\leq c_2^q t_{n-qN-k+1}^q e^{c_1 t_{n-qN-k}},
\end{aligned}
\end{equation*}
which immediately yields $\chi_1^{(q)} \leq c_2^q t_{n-qN}^q e^{c_1 t_{n-qN-1}} \lesssim 1$. Based on (\ref{11.17e3}), we know that $\mathcal{W}_k^{(q)}-\mathcal{W}_{k+1}^{(q)}=c_2 \rho\chi_{k+N}^{(q-1)}>0$. So, it follow from (\ref{11.17e4}) that $\chi_k^{(q)} > \chi_{k+1}^{(q)} \geq 0$. Therefore, from the mathematical induction, it can be concluded that (\ref{equ-3.33}) holds.
$\quad\Box$

Using the above lemmas to investigate stability of the developed numerical scheme, we have the following theorem.
\begin{theorem} \label{the-3.2}
Suppose that $u_h^n$ and $w_h^n$ are solutions to the numerical scheme (\ref{equ-discrete}) based on the initial values $\phi_h^n$ and $\tilde{\phi}_h^n$, respectively. Define $\ell_h^n = \phi_h^n - \tilde{\phi}_h^n$ and $\delta_h^n = u_h^n - w_h^n$, then we can obtain
    \begin{equation}\label{10.18e1}
        \|\delta_h^n\| \lesssim (1+c_1\rho)\|\delta_h^0\|+c_2 \rho \sum_{k=1}^{N+1}\|\ell_h^{k-1-N}\|, \  1\leq n \leq KN.
    \end{equation}
\end{theorem}
\noindent\textbf{Proof.} Taking $v_h=\delta_h^i$, it follows from (\ref{equ-discrete}) that
\begin{equation}\label{equ-3.1.3}
    (\mathcal{D}^{\alpha}\delta_h^i,\delta_h^i)+\mathcal{B}(\delta_h^i,\delta_h^i)=(\mathcal{J}^{1-\alpha}(f(x,t_i,u_h^i,u_h^{i-N})-f(x,t_i,w_h^i,w_h^{i-N})),\delta_h^i).
\end{equation}
Since \cite{Huang2021robust} shows $(\mathcal{D}^{\alpha}\delta_h^i,\delta_h^i) \geq (\mathcal{D}^{\alpha}\|\delta_h^i\|)\|\delta_h^i\|$, using the coercivity of $\mathcal{B}(\delta_h^i,\delta_h^i)$, the Cauchy-Schwarz inequality and the Lipschitz condition (\ref{Lipschitz condition}) to (\ref{equ-3.1.3}) yields
\begin{equation*}
\begin{aligned}
    (\mathcal{D}^{\alpha}\|\delta_h^i\|)\cdot\|\delta_h^i\| &\leq \|\mathcal{J}^{1-\alpha}(f(x,t_i,u_h^i,u_h^{i-N})-f(x,t_i,w_h^i,w_h^{i-N}))\|\cdot\|\delta_h^i\| \\
    & \leq c_1\mathcal{J}^{1-\alpha}\|\delta_h^i\| \cdot \|\delta_h^i\|+c_2\mathcal{J}^{1-\alpha}\|\delta_h^{i-N}\| \cdot \|\delta_h^i\|,
\end{aligned}
\end{equation*}
i.e.,
\begin{equation}\label{equ-3.1.4}
    \sum_{k=1}^i\varsigma_{i-k}\nabla_t\|\delta_h^k\| \leq c_1 \rho \sum_{k=1}^i\varsigma_{i-k}\|\delta_h^{k-1}\|+c_2 \rho \sum_{k=1}^i\varsigma_{i-k}\|\delta_h^{k-1-N}\|.
\end{equation}
 We multiply both sides of (\ref{equ-3.1.4}) by $P_{n-i}$, sum over $i$ from $1$ to $n$, and use the fact
 \begin{equation}\label{11.18e4}
     \sum_{i=1}^n P_{n-i}\sum_{k=1}^i \varsigma_{i-k}\mu^k = \sum_{k=1}^n \big(\sum_{i=k}^n P_{n-i}\varsigma_{i-k}\big)\mu^k = \sum_{k=1}^n \mu^k
 \end{equation}
 from Lemma \ref{lem:3.1} to obtain
\begin{equation}\label{equ-3.1.6}
\begin{aligned}
    \|\delta_h^n\| &\leq \|\delta_h^0\|+c_1 \rho\sum_{k=1}^n\|\delta_h^{k-1}\| +c_2 \rho\sum_{k=1}^{N+1}\|\ell_h^{k-1-N}\|+c_2 \rho\sum_{k=N+2}^{n}\|\delta_h^{k-1-N}\|\\
    & \leq \mathcal{F}+c_1 \rho\sum_{k=1}^{n-1}\|\delta_h^{k}\|+c_2 \rho\sum_{k=N+1}^{n}\|\delta_h^{k-N}\|,
\end{aligned}
\end{equation}
where $\mathcal{F}:=(1+c_1\rho)\|\delta_h^0\|+c_2 \rho \sum\limits_{k=1}^{N+1}\|\ell_h^{k-1-N}\|$.

Let $\mathcal{K}=(\|\delta_h^n\|,\|\delta_h^{n-1}\|,\dots,\|\delta_h^1\|)^T$. Then, when $N+1 \leq n \leq KN$, (\ref{equ-3.1.6}) can be reformulated as
\begin{equation}\label{11.18e2}
\begin{aligned}
    \mathcal{K} \leq \mathcal{H_{\text{1}}}\mathcal{K}+\mathcal{H_{\text{2}}}\mathcal{K}+\mathcal{F}\mathcal{A},
\end{aligned}
\end{equation}
which implies $ (\mathcal{I}-\mathcal{H_{\text{1}}})\mathcal{K} \leq \mathcal{H_{\text{2}}}\mathcal{K}+\mathcal{F}\mathcal{A}$. Since $\mathcal{H}_1$ is a strictly upper triangular matrix with non-negative entries, its inverse matrix $(\mathcal{I}-\mathcal{H_{\text{1}}})^{-1}=\sum_{k=0}^{n-1}\mathcal{H}_1^k$ is inherently a non-negative matrix. Therefore, multiplying both sides by $(\mathcal{I}-\mathcal{H_{\text{1}}})^{-1}$ preserves the direction of the inequality yielding
\begin{equation}\label{11.18e1}
    \mathcal{K} \leq (\mathcal{I}-\mathcal{H_{\text{1}}})^{-1}\mathcal{H_{\text{2}}}\mathcal{K}+\mathcal{F}(\mathcal{I}-\mathcal{H_{\text{1}}})^{-1}\mathcal{A}.
\end{equation}
Noticing that $\mathcal{H}^j=[(\mathcal{I}-\mathcal{H_{\text{1}}})^{-1}\mathcal{H_{\text{2}}}]^j=\mathcal{O}, \ j \ge\lceil \frac{n}{N}\rceil$, using (\ref{11.18e1}) repeatedly leads to
\begin{equation}\label{equ-3.1.8}
    \begin{aligned}
       \mathcal{K}
       &\leq \mathcal{F} \sum_{q=0}^{j-1}[(\mathcal{I}-\mathcal{H_{\text{1}}})^{-1}\mathcal{H_{\text{2}}}]^q(\mathcal{I}-\mathcal{H_{\text{1}}})^{-1}\mathcal{A}.
    \end{aligned}
\end{equation}
Since the first elements of $\mathcal{K}$ and $\mathcal{H}^q(\mathcal{I}-\mathcal{H_{\text{1}}})^{-1}\mathcal{A}$ are $\|\delta_h^n\|$ and $\chi_1^{(q)}$, respectively, calculating the right side of the inequality (\ref{equ-3.1.8}) and applying $\chi_1^{(q)} \lesssim 1$ from Lemma \ref{lem:3.2} yield $\|\delta_h^n\| \leq \mathcal{F}\sum_{q=0}^{j-1}\chi_1^{(q)} \lesssim \mathcal{F}$, which gives (\ref{10.18e1}) for $N+1 \leq n \leq KN$. Moreover, when $1 \leq n \leq N$, the last summation in (\ref{equ-3.1.6}) vanishes and hence (\ref{11.18e2}) directly reduces to
\begin{equation}\label{11.19e1}
    \mathcal{K} \leq \mathcal{H_{\text{1}}}\mathcal{K}+\mathcal{F}\mathcal{A},
\end{equation}
which implies $\mathcal{K}\leq \mathcal{F}(\mathcal{I}-\mathcal{H_{\text{1}}})^{-1}\mathcal{A}$. Similar to the discussion of (\ref{11.18e1}), the first element of $(\mathcal{I}-\mathcal{H_{\text{1}}})^{-1}\mathcal{A}$ satisfies $\chi_1^{(0)} \lesssim 1$ that leads to $\|\delta_h^n\| \leq \mathcal{F}\chi_1^{(0)} \lesssim \mathcal{F}$. So,  (\ref{10.18e1}) holds for $1 \leq n \leq N$.
$\quad\Box$

In order to investigate the convergence, we firstly present a useful lemma.

\begin{lem}\label{lem-3.3}
    Assume that $\{z^n\}$ and $\{\Lambda^n\}$ are non-negative sequences satisfying
    \begin{equation}\label{equ-4.10.1}
    z^n \leq
    \begin{cases}
        c_1 \rho \sum\limits_{k=1}^{n-1} z^{k} + \Lambda^n, \ 1 \leq n \leq N,\\
        c_1 \rho \sum\limits_{k=1}^{n-1} z^{k} + c_2 \rho \sum\limits_{k=N+1}^n z^{k-N} + \Lambda^n, \ N+1 \leq n \leq KN.
    \end{cases}
    \end{equation}
    Then one has $z^n \lesssim \Lambda^n + \rho \sum_{k=1}^{n-1} \Lambda^k$ for $1 \leq n \leq KN$.
\end{lem}
\noindent\textbf{Proof.} For $1 \leq n \leq KN$, let $y^s = \max\{z^s - \Lambda^s, 0\}$ for $1 \leq s \leq n$, $\mathcal{G}_n = (c_1 + c_2)\rho \sum_{k=1}^{n-1} \Lambda^k$ and $\mathcal{Y} = [y^n, y^{n-1}, \dots, y^1]^T$. Noting that $y^s \geq 0$ and $z^s \leq y^s + \Lambda^s$, substituting this into (\ref{equ-4.10.1}) yields $y^s \leq c_1 \rho \sum_{k=1}^{s-1} y^{k} + \mathcal{G}_n$ for $1 \leq s \leq N$, and $y^s \leq c_1 \rho \sum_{k=1}^{s-1} y^{k} + c_2 \rho \sum_{k=N+1}^s y^{k-N} + \mathcal{G}_n$ for $N+1 \leq s \leq n$. If $1 \leq n \leq N$, we directly obtain $\mathcal{Y} \leq \mathcal{H}_{\text{1}}\mathcal{Y} + \mathcal{G}_n \mathcal{A}$, where $\mathcal{A}$ is defined in Lemma \ref{lem:3.2}; and if $N+1 \leq n \leq KN$, we have $\mathcal{Y} \leq \mathcal{H}_{\text{1}}\mathcal{Y} + \mathcal{H}_{\text{2}}\mathcal{Y} + \mathcal{G}_n \mathcal{A}$. Similar to the discussion of (\ref{11.18e2}) and (\ref{11.19e1}), replacing $\mathcal{K}$ and $\mathcal{F}$ with $\mathcal{Y}$ and $\mathcal{G}_n$ in the proof of Theorem \ref{the-3.2} immediately gives $y^n \lesssim \mathcal{G}_n$, which together with $z^n \leq \Lambda^n + y^n$ yields $z^n \lesssim \Lambda^n + \rho \sum_{k=1}^{n-1} \Lambda^k$.
$\quad\Box$

Define a projection operator $R_h: H^1_0(\Omega) \to S_h$, which satisfies $\mathcal{B}(R_hu,v)=\mathcal{B}(u,v),\forall v \in S_h$. If $u \in H^1_0(\Omega) \cap H^2(\Omega) $, it follows from \cite{VGalerkin2007} that
\begin{equation}\label{equ-4.0.1}
    \|u-R_hu\| \leq Ch^2\|u\|_{H^2(\Omega)}.
\end{equation}
Based on the above results, we state a local temporal error estimate for the constructed numerical scheme (\ref{equ-discrete}).

\begin{theorem}\label{the-3.3}
    Assume that $u$ is the solution of the problem (\ref{equ-1.1})--(\ref{equ-1.3}) satisfying the regularity condition (\ref{equ-1.4})--(\ref{equ-1.5}), $u \in L^{\infty}(-\tau,K\tau;H^2(\Omega)),\partial_tu \in L^1(-\tau,K\tau;H^2(\Omega))$, and $u_h^v,-N \leq v \leq 0$ is the suitable approximation of $\phi(x,t_v)$,  holding $\|u_h^v-\phi(x,t_v)\| \lesssim h^2$. Then, the numerical solution $u_h^n$ to (\ref{equ-discrete}) satisfies
    \begin{equation}\label{equ-4.1.00}
    ||u^n-u_h^n|| \lesssim
        \begin{cases}
            \rho +\rho^{\min\{2-\alpha,\sigma_1+1-\alpha\}} t_n^{\alpha-1}+h^2, \quad 1 \leq n \leq N, \\
            \rho^{\min\{1,\sigma_1+1-\alpha\}} +h^2, \quad N+1 \leq n \leq  KN.
        \end{cases}
    \end{equation}
\end{theorem}

\noindent\textbf{Proof.} Let $r_h^n = u^n - R_h u^n$ and $\epsilon_h^n = R_h u^n - u_h^n$ so that $u^n - u_h^n = r_h^n + \epsilon_h^n$. From (\ref{equ-4.0.1}) and $u \in L^{\infty}(-\tau, K\tau; H^2(\Omega))$, we have $\|r_h^n\| \lesssim h^2$. Thus it suffices to discuss $\|\epsilon_h^n\|$. For $1 \leq n \leq KN$, since taking the inner product of (\ref{equ-2.1.0}) implies
\begin{equation}\label{11.19e3}
    ({}_0^C D_t^{\alpha} u^n, v_h)+\mathcal{B}(u^n,v_h)=({}_0I_t^{1-\alpha}f(x,t_n,u^n,u^{n-N}),v_h), \ v_h \in S_h,
\end{equation}
subtracting (\ref{equ-discrete}) from (\ref{11.19e3}) gives
\begin{equation}\label{equ-4.1.2}
\begin{aligned}
    (\mathcal{D}^{\alpha}\epsilon_h^n, v_h) + \mathcal{B}(\epsilon_h^n, v_h)
    =&\, (\mathcal{J}^{1-\alpha}[f(x,t_n,u^n, u^{n-N}) - f(x,t_n,u_h^n, u_h^{n-N})], v_h) \\
    &\, + ((R_{\mathcal{J}}^{1-\alpha})^{n-N}, v_h) - ((R^{\alpha}_{\mathcal{D}})^n, v_h) - (\mathcal{D}^{\alpha}r_h^n, v_h),
\end{aligned}
\end{equation}
where $(R_{\mathcal{J}}^{1-\alpha})^{n-N} := ({}_0I_t^{1-\alpha} - \mathcal{J}^{1-\alpha}) f(x,t_n,u^n,u^{n-N})$, $(R^{\alpha}_{\mathcal{D}})^n := ({}_0^C D_t^{\alpha} - \mathcal{D}^{\alpha})u^n$ and $\mathcal{B}(r_h^n, v_h) = 0$ is used. Taking $v_h = \epsilon_h^n$ in (\ref{equ-4.1.2}), and using the Lipschitz condition (\ref{Lipschitz condition}) and the facts $\mathcal{B}(\epsilon_h^n, \epsilon_h^n) \geq 0$, $(\mathcal{D}^{\alpha}\epsilon_h^n,\epsilon_h^n) \geq (\mathcal{D}^{\alpha}\|\epsilon_h^n\|)\|\epsilon_h^n\|$, we have
\begin{equation}\label{equ-4.1.3}
    \mathcal{D}^{\alpha}\|\epsilon_h^n\| \leq c_1 \mathcal{J}^{1-\alpha}\|\epsilon_h^n\| + c_2 \mathcal{J}^{1-\alpha}\|\epsilon_h^{n-N}\| + \mathcal{Q}^n,
\end{equation}
where $\mathcal{Q}^n := \|\mathcal{D}^{\alpha}r_h^n\| + c_1 \mathcal{J}^{1-\alpha}\|r_h^n\| + c_2 \mathcal{J}^{1-\alpha}\|r_h^{n-N}\|+\|(R_{\mathcal{J}}^{1-\alpha})^{n-N}\| + \|(R^{\alpha}_{\mathcal{D}})^n\|$. An argument similar to that used in (\ref{equ-3.1.4})--(\ref{equ-3.1.6}) yields
\begin{equation}\label{equ-4.1.8}
\|\epsilon_h^n\| \leq
\begin{cases}
    c_1 \rho \sum\limits_{k=1}^{n-1} \|\epsilon_h^{k}\|+\varpi^n,\ 1\le n \le N,\\
    c_1 \rho \sum\limits_{k=1}^{n-1} \|\epsilon_h^{k}\| + c_2 \rho \sum\limits_{k=N+1}^n \|\epsilon_h^{k-N}\| + \varpi^n, \ N+1\le n \le KN,
\end{cases}
\end{equation}
with $\varpi^n := (1+c_1\rho)\|\epsilon_h^0\| + c_2 \rho \sum_{k=0}^{\min\{n-1,N\}}\|\epsilon_h^{k-N}\| + \sum_{i=1}^n P_{n-i}\mathcal{Q}^i$.

Now we firstly discuss the upper bound of $\varpi^n$ for $N+1 \le n \le KN$. First, the assumption of $u_h^v,-N \leq v \leq 0$ guarantees that $(1+c_1\rho)\|\epsilon_h^0\| + c_2 \rho \sum_{k=0}^{N}\|\epsilon_h^{k-N}\| \lesssim h^2$. For the first, second and third terms of $\mathcal{Q}^i$, the combination of (\ref{11.18e4}), (\ref{equ-4.0.1}), $u \in L^{\infty}(-\tau, K\tau; H^2(\Omega))$ and $\partial_t u \in L^1(-\tau, K\tau; H^2(\Omega))$ leads to
\begin{equation}\label{equ-proj-bounds}
\begin{aligned}
    &\sum_{i=1}^n P_{n-i}\left(\|\mathcal{D}^{\alpha}r_h^i\|+c_1 \mathcal{J}^{1-\alpha}\|r_h^i\| + c_2 \mathcal{J}^{1-\alpha}\|r_h^{i-N}\|\right) \\
    \leq &\sum_{i=1}^n P_{n-i} \left( \frac{1}{\rho}\mathcal{J}^{1-\alpha}\left\|\int_{t_{i-1}}^{t_i} \partial_t r_h^i dt\right\|+c_1 \mathcal{J}^{1-\alpha}\|r_h^i\| + c_2 \mathcal{J}^{1-\alpha}\|r_h^{i-N}\|\right)\\
    \leq & \sum_{k=1}^n \int_{t_{k-1}}^{t_k} \|\partial_t r_h^k\|dt+\rho \sum_{k=1}^n \left(c_1\|r_h^{k-1}\| +c_2\|r_h^{k-1-N}\|\right)\\
    \lesssim& \, h^2.
\end{aligned}
\end{equation}
For the fourth term of $\mathcal{Q}^i$, noting that $t_i = i\rho \geq \rho$ for $1 \leq i \leq N$ and $t_i - \tau \geq \rho$ for $N+1 \leq i \leq n$, the local truncation error of $\|(R_{\mathcal{J}}^{1-\alpha})^{i-N}\|$ in Lemma \ref{lem-2.1} and the property $\sum_{i=1}^n P_{n-i} \lesssim 1$ in Lemma \ref{lem:3.1} obviously give $\sum_{i=1}^n P_{n-i}\|(R_{\mathcal{J}}^{1-\alpha})^{i-N}\| \lesssim \rho^{\min\{1, \sigma_1+1-\alpha\}}$. Moreover, since $\big(\frac{\rho}{t_i}\big)^{\min\{2-\alpha,\sigma_1+1\}} \leq \big(\frac{\rho}{t_i}\big)^{2-\alpha} + \big(\frac{\rho}{t_i}\big)^{\sigma_1+1}$, $t_i - \tau \geq \rho$ and $\sigma_2 \geq \sigma_1$, for the fifth term of $\mathcal{Q}^i$, it follows from Lemma \ref{lem-2.2} that
\begin{equation}\label{11.20e1}
\|(R_{\mathcal{D}}^{\alpha})^i\| \lesssim
    \begin{cases}
        \rho^{\sigma_1-\alpha}(i^{\sigma_1-2} + i^{-\alpha-1}), \ 1\le i \le N,\\
        \rho^{\min\{2-\alpha,\sigma_1+1-\alpha\}}, \ N+1 \le i \le n.
    \end{cases}
\end{equation}
Combining Lemma \ref{lem:3.1} and (\ref{11.20e1}), we know that
\begin{equation}\label{11.20e2}
\sum_{i=1}^N P_{n-i}\|(R_{\mathcal{D}}^{\alpha})^i\|\lesssim
    \begin{cases}
        \rho^{\sigma_1+1-\alpha}t_n^{\alpha-1}, \ \sigma_1 \in (0,1),\\
        \rho^{2-\alpha}t_n^{\alpha+\sigma_1-2} + \rho^{\sigma_1+1-\alpha}t_n^{\alpha-1}, \ \sigma_1 \in (1,2),
    \end{cases}
\end{equation}
 which yields $\sum_{i=1}^N P_{n-i}\|(R_{\mathcal{D}}^{\alpha})^i\| \lesssim \rho^{\min\{2-\alpha,\sigma_1+1-\alpha\}}$; and $\sum_{i=N+1}^n P_{n-i}\|(R_{\mathcal{D}}^{\alpha})^i\| \lesssim \rho^{\min\{2-\alpha,\sigma_1+1-\alpha\}}$. These results means that $\sum_{i=1}^n P_{n-i}\|(R_{\mathcal{D}}^{\alpha})^i\| \lesssim \rho^{\min\{2-\alpha,\sigma_1+1-\alpha\}}$. Therefore, based on the above discussions, we can conclude that
 \begin{equation}\label{11.20e3}
      \varpi^n \lesssim \rho^{\min\{1, \sigma_1+1-\alpha\}} + h^2, \ N+1 \leq n \leq KN.
 \end{equation}
 In addition, it is clear that, following an analogous argument (\ref{equ-proj-bounds})--(\ref{11.20e2}) to $\varpi^n$ on the case $1\le n \le N$, it directly yields
\begin{equation}\label{equ-4.1.16}
    \varpi^n \lesssim \rho + \rho^{\min\{2-\alpha,\sigma_1+1-\alpha\}} t_n^{\alpha-1} + h^2, \quad 1 \leq n \leq N.
\end{equation}

Applying Lemma \ref{lem-3.3} to (\ref{equ-4.1.8}) gives
\begin{equation}\label{11.21e1}
    \|\epsilon_h^n\| \lesssim \varpi^n + \rho \sum_{k=1}^{n-1}\varpi^k, \ 1 \leq n \leq KN.
\end{equation}
Since $t^{\alpha-1}$ is decreasing, it holds that $\rho \sum_{k=1}^m t_k^{\alpha-1} \leq \int_0^{t_m} t^{\alpha-1}dt = \frac{t_m^{\alpha}}{\alpha} \lesssim 1$ for $1 \leq m \leq N$. Therefore, substituting (\ref{11.20e3}) and (\ref{equ-4.1.16}) into (\ref{11.21e1}) lead to
\begin{equation}\label{equ-eps-N1}
    \|\epsilon_h^n\| \lesssim \varpi^n + \rho \sum_{k=1}^N \varpi^k + \rho \sum_{k=N+1}^{n-1} \varpi^k \lesssim \rho^{\min\{1, \sigma_1+1-\alpha\}} + h^2, \quad N+1 \leq n \leq KN.
\end{equation}
Similarly, substituting (\ref{equ-4.1.16}) and using $t_{n-1}^{\alpha} \leq t_n^{\alpha} \leq \tau t_n^{\alpha-1}$ into (\ref{11.21e1}), we obtain
\begin{equation}\label{equ-eps-1N}
    \|\epsilon_h^n\| \lesssim \varpi^n + \rho \sum_{k=1}^{n-1} \varpi^k \lesssim \rho + \rho^{\min\{2-\alpha,\sigma_1+1-\alpha\}} t_n^{\alpha-1} + h^2, \quad 1 \leq n \leq N.
\end{equation}
Finally, combining (\ref{equ-eps-N1}) and (\ref{equ-eps-1N}) with $\|u^n - u_h^n\| \leq \|r_h^n\| + \|\epsilon_h^n\|$ and $\|r_h^n\| \lesssim h^2$, arrive at (\ref{equ-4.1.00}).
$\quad\Box$

\section{Numerical experiment}\label{sec-5}
This section presents a numerical example on uniform time meshes to validate the theoretical results. Instead of prescribing an analytical exact solution, we consider (\ref{equ-1.1})--(\ref{equ-1.3}) with a initial function and a nonlinear source term $f(x,t,u(x,t),u(x,t-\tau))$ satisfying the Lipschitz condition (\ref{Lipschitz condition}). The test is conducted in the spatiotemporal domain $(0,1) \times (0,3]$. We denote $E_2(h,N,i,j) = \max_{iN+1 \le n \le jN} \|{\hat{u}}^n - u_h^n\|$ to quantify the numerical errors, where $\hat{u}^n$ denotes the numerical solution on a finer mesh, and use $order_t$ and $order_s$ to represent the temporal and spatial convergence orders, respectively.

\begin{example}\label{exa-5.1}
We set $\tau=1$, $p=\frac{1}{5}$ in the problems (\ref{equ-1.1})--(\ref{equ-1.3}), and take the nonlinear source term as
\begin{equation*}
f(x,t,u(x,t),u(x,t-1))=-\sin(u(x,t))+\frac{u(x,t-1)}{1+u^2(x,t-1)}+\sin(\pi x)\kappa(t),
\end{equation*}
where the piecewise function $\kappa(t):=
        \begin{cases}
        t^{1+\frac{\gamma_1}{2}}, &t\in(0,1],\\
        t^{1+\frac{\gamma_1}{2}}+(t-1)^{1+\frac{\gamma_2}{2}}, &t\in(1,2],\\
        t^{1+\frac{\gamma_1}{2}}+(t-1)^{1+\frac{\gamma_2}{2}}+(t-2)^{2+\frac{\gamma_2}{2}}, &t\in(2,3],
    \end{cases}$
and $\gamma_1, \gamma_2 \in (0,1)\cup(1,2)$ with $\gamma_1 \leq \gamma_2$.
For this problem, the initial function is chosen as $\phi(x,t)=\sin(\pi x)(1+t)$.
\end{example}

We evaluate the temporal and spatial convergence rates of Example \ref{exa-5.1} in Tables \ref{tab:exa2-temporal-a}--\ref{tab:exa2-spatial} for $(\alpha, \gamma_1) = (0.6, 0.4)$, $(0.7, 0.8)$, and $(0.8, 1.6)$ with $\gamma_2 = 1.8$, respectively.
Table \ref{tab:exa2-temporal-a} present the test results for temporal numerical accuracy with fixed $h = 1/5000$. In Table \ref{tab:exa2-temporal-a}, the temporal error $E_2(h,N,0,1)$ shows convergence order $\alpha$ on $t \in (0,1]$, whereas $E_2(h,N,1,3)$ recovers first-order accuracy on $t \in (1,3]$. Next, we fix $\rho = 1/40000$ to examine the spatial numerical accuracy. As reported in Table \ref{tab:exa2-spatial}, the error $E_2(h,N,1,3)$ consistently exhibits second-order spatial convergence rate for all parameter pairs, unaffected by the initial temporal regularity. Overall, the numerical results in Tables \ref{tab:exa2-temporal-a}--\ref{tab:exa2-spatial} confirm the error estimates in Theorem \ref{the-3.3}.

\begin{table}[htbp]
\caption{Temporal accuracy of Example \ref{exa-5.1} with $h = 1/5000$ and $\gamma_2 = 1.8$.}\label{tab:exa2-temporal-a}
\begin{center}
\renewcommand{\arraystretch}{0.85}
\setlength{\tabcolsep}{5pt}
\normalsize
\begin{tabular}{cccccccc}
\hline
$(i, j)$ & $\rho$ & \multicolumn{2}{c}{$(\alpha,\gamma_1)=(0.6, 0.4)$} & \multicolumn{2}{c}{$(\alpha,\gamma_1)=(0.7, 0.8)$} & \multicolumn{2}{c}{$(\alpha,\gamma_1)=(0.8, 1.6)$} \\
\cline{3-4} \cline{5-6} \cline{7-8}
 & & $E_2(h,N,i,j)$ & $\operatorname{rate}_{t}$ & $E_2(h,N,i,j)$ & $\operatorname{rate}_{t}$ & $E_2(h,N,i,j)$ & $\operatorname{rate}_{t}$ \\
\hline
         & $1/200$  & 5.4338e-03 & $-$    & 2.9201e-03 & $-$    & 1.5287e-03 & $-$    \\
         & $1/400$  & 3.6317e-03 & 0.5813 & 1.8173e-03 & 0.6842 & 8.8757e-04 & 0.7844 \\
$(0,1)$ & $1/800$  & 2.4134e-03 & 0.5896 & 1.1237e-03 & 0.6936 & 5.1204e-04 & 0.7936 \\
         & $1/1600$ & 1.5989e-03 & 0.5940 & 6.9294e-04 & 0.6974 & 2.9473e-04 & 0.7969 \\
         & $\min\{1,\sigma_1\}$ & $-$ & $0.6$ & $-$ & $0.7$ & $-$ & $0.8$ \\
\hline
         & $1/200$  & 2.8488e-03 & $-$    & 3.5634e-03 & $-$    & 5.8263e-03 & $-$    \\
         & $1/400$  & 1.4103e-03 & 1.0144 & 1.7557e-03 & 1.0212 & 2.8600e-03 & 1.0266 \\
$(1,3)$ & $1/800$  & 6.9931e-04 & 1.0120 & 8.6646e-04 & 1.0188 & 1.4053e-03 & 1.0251 \\
         & $1/1600$ & 3.4733e-04 & 1.0096 & 4.2840e-04 & 1.0162 & 6.9157e-04 & 1.0230 \\
         & $\min\{1,\sigma_1\!+\!1\!-\!\alpha\}$ & $-$ & $1$ & $-$ & $1$ & $-$ & $1$ \\
\hline
\end{tabular}
\end{center}
\end{table}

\begin{table}[htbp]
\caption{Spatial accuracy for Example \ref{exa-5.1} with $\rho = 1/40000$ and $\gamma_2 = 1.8$.}\label{tab:exa2-spatial}
\begin{center}
\renewcommand{\arraystretch}{0.85}
\setlength{\tabcolsep}{5pt}
\normalsize
\begin{tabular}{ccccccc}
\hline
$h$ & \multicolumn{2}{c}{$(\alpha,\gamma_1)=(0.6, 0.4)$} & \multicolumn{2}{c}{$(\alpha,\gamma_1)=(0.7, 0.8)$} & \multicolumn{2}{c}{$(\alpha,\gamma_1)=(0.8, 1.6)$} \\
\cline{2-3} \cline{4-5} \cline{6-7}
 & $E_2(h,N,1,3)$ & $\operatorname{rate}_{s}$ & $E_2(h,N,1,3)$ & $\operatorname{rate}_{s}$ & $E_2(h,N,1,3)$ & $\operatorname{rate}_{s}$ \\
\hline
$1/8$    & 1.2241e-02 & $-$    & 1.4194e-02 & $-$    & 1.9703e-02 & $-$    \\
$1/16$   & 3.1063e-03 & 1.9784 & 3.6045e-03 & 1.9775 & 5.0044e-03 & 1.9772 \\
$1/32$   & 7.7949e-04 & 1.9946 & 9.0465e-04 & 1.9944 & 1.2561e-03 & 1.9943 \\
$1/64$   & 1.9505e-04 & 1.9987 & 2.2638e-04 & 1.9986 & 3.1433e-04 & 1.9986 \\
\hline
\end{tabular}
\end{center}
\end{table}

\section{Conclusions}\label{sec-6}
Although numerical methods for linear time-fractional delay diffusion problems are well developed, extending these standard numerical analysis techniques to the corresponding nonlinear problems often involve tedious recursive arguments due to the deep coupling among the nonlinear source term, the discrete fractional operators and the delayed state.
To numerically solve problem (\ref{equ-1.1})--(\ref{equ-1.3}) under the uniform time mesh, we construct the fully discrete finite element scheme (\ref{equ-discrete}) by employing the L1 approximation and the fractional left rectangle formula to discretize the fractional operators.
Under the regularity conditions (\ref{equ-1.4})--(\ref{equ-1.5}) near $t=0$ and $t=\tau$, interval-dependent truncation error bounds are derived for the two temporal approximations.
Furthermore, for the matrix form of the numerical scheme,
we separate the current-step and delayed coupling matrices and invert the current-step factor to construct a composite nilpotent iteration matrix.
By introducing the discrete coefficients $\{P_k\}$ to eliminate the fractional convolution weights and then applying the matrix decoupling,
we establish unconditional stability and local-in-time convergence without a growing Mittag-Leffler factor for the devised numerical scheme. The obtained error estimate shows second-order spatial accuracy alongside a temporal order of $\min\{1, \sigma_1\}$ on $(0,\tau]$ and an enhanced order of $\min\{1, \sigma_1+1-\alpha\}$ across $(\tau, K\tau]$, which reaches first-order whenever $\sigma_1 \ge \alpha$. These results are conformed by some numerical tests.



\begin{thebibliography}{99}
\expandafter\ifx\csname url\endcsname\relax
  \def\url#1{\texttt{#1}}\fi
\expandafter\ifx\csname urlprefix\endcsname\relax\def\urlprefix{URL }\fi
\expandafter\ifx\csname href\endcsname\relax
  \def\href#1#2{#2} \def\path#1{#1}\fi

\bibitem{Schiesser2020Time} W.E. Schiesser, Time delay ODE/PDE models: applications in biomedical science and engineering,  Boca Raton: CRC Press, 2020.

\bibitem{Smithw2010An} H. Smith, An introduction to delay differential equations with applications to the life sciences, New York: Springer, 2010.

\bibitem{Polyanin2024Delay} A.D. Polyanin, V.G. Sorokin, A.I. Zhurov, Delay ordinary and partial differential equations, Boca Raton: CRC Press, 2024.

\bibitem{Rihan2021Delay} F.A. Rihan, Delay differential equations and applications to biology, Springer, Singapore, 2021.

\bibitem{R2016Controllability} R. Nirmala, K. Balachandran, L. Rodr\'iguez-Germa, J.J. Trujillo, Controllability of nonlinear fractional delay dynamical systems, Rep. Math. Phys. 77 (2016) 87–104.

\bibitem{Carvalho2017A} A. Carvalho, C. Pinto, A delay fractional order model for the co-infection of malaria and HIV/AIDS, Int. J. Dyn. Control. 5 (2017) 168--186.

\bibitem{S2020Fractional} S.A. Rakhshan, S. Effati, Fractional optimal control problems with time-varying delay: a new delay fractional Euler-Lagrange equations, J. Franklin Inst. 357 (2020) 5954--5988.

\bibitem{F2021Fractional} F. Rihan, A. Arafa, R. Rakkiyappan, C. Rajivganthi, Y. Xu, Fractional-order delay differential equations for the dynamics of hepatitis C virus infection with IFN-treatment, Alex. Eng. J. 60 (2021) 4761--4774.

\bibitem{Zhou2023Pattern} J. Zhou, Y. Ye, A. Arenas, S. G\'omez, Y. Zhao, Pattern formation and bifurcation analysis of delay induced fractional-order epidemic spreading on networks, Chaos Soliton. Fract. 174 (2023) 113805.

\bibitem{H2024Modeling} H. Li, G. Rahman, H. Naz, J. G\'omez-Aguilar, Modeling of implicit multi term fractional delay differential equation: application in pollutant dispersion problem, Alex. Eng. J. 94 (2024) 1--22.

\bibitem{Zhang2017Analysis} Q. Zhang, M. Ran, D. Xu, Analysis of the compact difference scheme for the semilinear fractional partial differential equation with time delay, Appl. Anal. 96 (2017) 1867--1884.

\bibitem{Li2018Convergence} L. Li, B. Zhou, X. Chen, Z. Wang, Convergence and stability of compact finite difference method for nonlinear time fractional reaction-diffusion equations with delay, Appl. Math. Comput. 337 (2018) 144--152.

\bibitem{Zhang2022Compact} Q. Zhang, L. Liu, C. Zhang, Compact scheme for fractional diffusion-wave equation with spatial variable coefficient and delays, Appl. Anal. 101 (2022) 1911--1932.

\bibitem{Zhao2018A} Y. Zhao, P. Zhu, W. Luo, A fast second-order implicit scheme for non-linear time-space fractional diffusion equation with time delay and drift term, Appl. Math. Comput. 336 (2018) 231--248.

\bibitem{Li2024A} J. Li, X. Kang, X. Shi, Y. Song, A second-order numerical method for nonlinear variable-order fractional diffusion equation with time delay, Math. Comput. Simul. 219 (2024) 101--111.

\bibitem{Ran2023A} M. Ran, Z. Feng, A stable second-order difference scheme for the generalized time-fractional non-Fickian delay reaction-diffusion equations, Numer. Algorithms. 93 (2023) 993--1012.

\bibitem{Kumar2022A} D. Kumar, K. Nisar, A novel linearized Galerkin finite element scheme with fractional Crank–Nicolson method for the nonlinear coupled delay subdiffusion system with smooth solutions, Math. Methods Appl. 45 (2022) 1377--1401.

\bibitem{Mohebbi2019Finite} A. Mohebbi, Finite difference and spectral collocation methods for the solution of semilinear time fractional convection-reaction-diffusion equations with time delay, J. Appl. Math. Comput. 61 (2019) 635--656.

\bibitem{Omran2022An} A. Omran, M. Zaky, A. Hendy, V. Pimenov, An easy to implement linearized numerical scheme for fractional reaction–diffusion equations with a prehistorical nonlinear source function, Math. Comput. Simul. 200 (2022) 218--239.

\bibitem{Zaky2023An} M. Zaky, K. Bockstal, T. Taha, A. Hendy, An L1 type difference/Galerkin spectral scheme for variable-order time-fractional nonlinear diffusion–reaction equations with fixed delay, J. Comput. Appl. Math. 420 (2023) 114832.

\bibitem{Hendy2019A} A. Hendy, J. Mac\'ias-D\'iaz, A novel discrete Gronwall inequality in the analysis of difference schemes for time-fractional multi-delayed diffusion equations, Commun. Nonlinear Sci. Numer. Simul. 73 (2019) 110--119.

\bibitem{Tan2022L1} T. Tan, W. Bu, A. Xiao, L1 method on nonuniform meshes for linear time-fractional diffusion equations with constant time delay, J. Sci. Comput. 92 (2022) 98.

\bibitem{Cen2023The} D. Cen, S. Vong, The tracking of derivative discontinuities for delay fractional equations based on fitted L1 method, Comput. Methods Appl. Math. 23 (2023) 591--601.

\bibitem{Cen2023Corrected} D. Cen, C. Ou, S. Vong, Corrected L-type method for multi-singularity problems arising from delay fractional equations, J. Sci. Comput. 97 (2023) 15.

\bibitem{Patel2025An} S. Patel, S. Santra, R. Behera, An efficient hybrid numerical approach for time-fractional sub-diffusion equations with multi-singularities, Numer. Algorithms. 102 (2025) 1--38.

\bibitem{VGalerkin2007} V. Thom\'ee, Galerkin finite element methods for parabolic problems, Berlin: Springer, 2006.

\bibitem{Peng2025Pointwise} Y. Peng, D. Cen, S. Vong, Pointwise error estimation for L1 method in fractional time-delay reaction-diffusion equations with multiple singularities, Numer. Methods Partial Differ. Equ. 41 (2025) e70032.

\bibitem{Bu2024Finite} W. Bu, S. Guan, X. Xu, Y. Tang, Finite element method for a generalized constant delay diffusion equation, Commun. Nonlinear Sci. Numer. Simul. 134 (2024) 108015.

\bibitem{Bu2025Local} W. Bu, X. Zheng, Local convergence analysis of L1/finite element scheme for a constant delay reaction-subdiffusion equation with uniform time mesh, Math. Comput. Simul. 237 (2025) 70--85.

\bibitem{Bu2025Grunwald} W. Bu, X. Zhang, W. Liao, Y. Zhao, Finite element method with Gr\" unwald-Letnikov type approximation in time for a constant time delay subdiffusion equation, J. Comput. Math. 44 (2026) 1683--1708.

\bibitem{Bu2025Finite} W. Bu, C. Nie, W. Liao, Finite element method for a constant time delay subdiffusion equation with Riemann-Liouville fractional derivative, J. Comput. Appl. Math. (2026) 117647.

\bibitem{Bu2026FiniteL} W. Bu, W. Liao, Y. Tang, Finite difference/finite element method for multi-term time fractional diffusion equation with constant delay, Commun. Nonlinear Sci. Numer. Simul. 155 (2026) 109616

\bibitem{Si2026Numerical} Q. Si, J. Wang, O. Lan, Numerical analysis of fractional diffusion equations with time-varying delay using non-uniform grids adapted to multiple weak singularities, Commun. Nonlinear Sci. Numer. Simul. (2026) 110008.

\bibitem{Peng2024Unconditionally} S. Peng, M. Li, Y. Zhao, F. Liu, F. Cao, Unconditionally convergent and superconvergent finite element method for nonlinear time-fractional parabolic equations with distributed delay, Numer. Algorithms. 95 (2024) 1643--1714.

\bibitem{Ou2024Variable} C. Ou, D. Cen, S. Vong, Variable-step L1 method combined with time two-grid algorithm for multi-singularity problems arising from two-dimensional nonlinear delay fractional equations, Commun. Nonlinear Sci. Numer. Simul. 139 (2024) 108270.

\bibitem{Liao2018Sharp} H. Liao, D. Li, J. Zhang, Sharp error estimate of the nonuniform L1 formula for linear reaction-subdiffusion equations, SIAM J. Numer. Anal. 56 (2018) 1112--1133.

\bibitem{Shen2024Second} J. Shen, F. Zeng, M. Stynes, Second-order error analysis of the averaged L1 scheme L1 for time-fractional initial-value and subdiffusion problems, Sci. China Math. 67 (2024) 1641--1664.

\bibitem{Li2021Sharp} D. Li, H. Qin, J. Zhang, Sharp pointwise-in-time error estimate of L1 scheme for nonlinear subdiffusion equations, J. Comput. Math. 42 (2024) 662--678.

\bibitem{Kelly2026Pointwise} S. Kelly, N. Kopteva, Pointwise-in-time error bounds for semilinear and quasilinear fractional subdiffusion equations on graded meshes, SIAM J. Numer. Anal. 64 (2026) 1320--1341.

\bibitem{Li2019Theory} C. Li, M. Cai, Theory and numerical approximations of fractional integrals and derivatives,
Philadelphia: SIAM, 2019.

\bibitem{Huang2021robust} C. Huang, H .Chen, N. An, $\beta$-robust superconvergent analysis of a finite element method for the distributed order time-fractional diffusion equation, J. Sci. Comput. 90 (2022) 44.

\end{thebibliography}
\end{document}